\documentclass[11pt,reqno]{amsart}
\usepackage[hmargin=1.05in,vmargin=1in,headheight=13pt,headsep=18pt]{geometry}
\usepackage[T1]{fontenc}
\usepackage{lmodern,amsmath,amssymb,microtype,mathtools}
\usepackage{xcolor}
\usepackage[
  pdftitle={Oh's conjecture on the area of the Clifford torus in CP2},
  colorlinks=true,linkcolor=blue!45!black,
  citecolor=blue!45!black,urlcolor=blue!55!black
]{hyperref}

\newtheorem{theorem}{Theorem}[section]
\newtheorem{lemma}[theorem]{Lemma}
\newtheorem{proposition}[theorem]{Proposition}
\numberwithin{equation}{section}
\newcommand{\CC}{\mathbb C}
\newcommand{\RR}{\mathbb R}
\newcommand{\ZZ}{\mathbb Z}
\newcommand{\FF}{\mathbb F}
\DeclareMathOperator{\Area}{Area}
\DeclareMathOperator{\tr}{tr}
\DeclareMathOperator{\Ham}{Ham}
\allowdisplaybreaks[2]
\title[Oh's volume minimization conjecture]
  {Oh's volume minimization conjecture for the Clifford torus in \(\mathbb{CP}^2\)}
  \author{Yong Luo}
\address{Mathematical Science Research Center, Chongqing University of
Technology, Chongqing 400054, P.R. China}
\email{yongluo-math@cqut.edu.cn}

\author{Hui Ma}
\address{Department of Mathematical Sciences, Tsinghua University, Beijing 100084,
P.R. China}
\email{ma-h@tsinghua.edu.cn}

\author{Jiabin Yin}
\address{School of Mathematics and Statistics, Xinyang Normal University,
Xinyang 464000, P.R. China}
\email{jiabinyin@126.com}


\begin{document}

\begin{abstract}
We propose a proof of Oh's conjecture that the Clifford torus
in the complex projective plane minimizes area in its Hamiltonian
isotopy class, with equality precisely for its projective unitary
images. For a Hamiltonian image of area at most that of the
Clifford torus, we use Floer actions and two isoperimetric
inequalities to exclude trivial Hopf holonomy along any shortest
conformal period. A Fourier expansion then gives the area bound
and characterizes equality.
\end{abstract}

\maketitle

\section{Introduction}

Let $\mathbb{CP}^n$ be the complex projective space with holomorphic sectional curvature 4. The Clifford torus $T^n\subset\mathbb{CP}^n$ is defined by
\[
 T^n=\bigl\{[Z_0:\cdots:Z_n]\in\mathbb{CP}^n\mid
              |Z_0|=\cdots=|Z_n|\bigr\}.
\]
It is Lagrangian with respect to the Fubini--Study form $\omega$.

For $n=1$, $T^1$ is a great circle of the round sphere
$\mathbb{CP}^1$. Its Hamiltonian images bisect the area of the sphere.
Hence the spherical isoperimetric inequality implies that $T^1$
minimizes length in its Hamiltonian isotopy class, with equality
precisely for great circles.

In 1990 Oh \cite[p.~516]{Oh90} asked whether $T^n$ likewise
minimizes volume in its Hamiltonian isotopy class for $n\ge2$.
In 1993 he formulated this question as the conjecture
\cite[pp.~176, 192]{Oh93} that
\[
 \operatorname{Vol}\bigl(\phi(T^n)\bigr)\ge\operatorname{Vol}(T^n)
 \qquad\text{for every }\phi\in\Ham(\mathbb{CP}^n,\omega).
\]

Oh proved that $T^n$ is Hamiltonian stable \cite{Oh90}.
He subsequently showed that, up to congruence, it is an isolated
local minimizer of volume under Hamiltonian deformations
 \cite{Oh93}.

Ono \cite{Ono} proved Hamiltonian stability and local volume
minimality under Hamiltonian deformations for all principal orbits
of the standard torus action on $\mathbb{CP}^n$. For $n\ge3$,
Iriyeh and Ono \cite{IO} showed that almost every such orbit admits
a Hamiltonian image of strictly smaller volume. Their result does
not apply to the Clifford torus.

In $\mathbb{CP}^2$, Urbano \cite{Urbano07} showed that
Oh's conjecture would follow from the existence of a smooth
area minimizer in the Hamiltonian isotopy class of $T^2$. More recently,
Luo, Ma and Yin \cite{LMY} proved that every embedded
minimal Lagrangian torus in $\mathbb{CP}^2$ is congruent~to~$T^2$.

Wang, Xie and Zhao \cite{WXZ} proved the Montiel--Urbano
conjecture \cite{MU} for Lagrangian tori in $\mathbb{CP}^2$,
extending earlier work of Ma, Mironov and Zuo \cite{MMZ}.
The resulting Willmore inequality involves the mean curvature
and does not directly imply Oh's area bound.

Integral geometry yields bounds on volume directly from
intersection counts. In the proof of the Kleiner--Oh theorem on
Hamiltonian volume minimality of $\mathbb{RP}^n\subset\mathbb{CP}^n$
\cite{Oh90}, Kleiner combined
Givental's lower bound of $n+1$ transverse intersections
\cite{Givental} with a Crofton formula.
Iriyeh, Ono and Sakai
\cite{IOS} proved the corresponding result for the
product of two great circles in $\mathbb{S}^2\times \mathbb{S}^2$.

Building on the Lagrangian intersection theory of Gromov
\cite{Gromov} and Floer \cite{Floer}, Cho \cite{Cho} proved
that $T^n$ meets each transverse Hamiltonian image in at least
$2^n$ points. Goldstein \cite[Sections~2--4]{Gold} combined
Cho's theorem with Howard's kinematic formula \cite{Howard} to obtain that if $L$ is in the hamiltonian isotopy class of $T^2$, then $\rm Area(L)\geq \frac{3}{\pi}Area(T^2)$.

In this paper we prove Oh's conjecture for $n=2$.
\begin{theorem}\label{main}
For every $\phi\in\Ham(\mathbb{CP}^2,\omega)$,
\[
 \Area(\phi(T^2))\ge \frac{4\pi^2}{3\sqrt3}.
\]
Equality holds if and only if $\phi(T^2)=gT^2$ for some $g\in\mathrm{PU}(3)$.
\end{theorem}

\subsection*{Outline of the proof}
Write $T=T^2$, $L=\phi(T)$, $A=\Area(L)$ and $A_0=\Area(T)$.
Assume $A\le A_0$. In Section~\ref{sec:horizontal} we reduce
the theorem to showing that every shortest conformal period of
$L$ has nontrivial Hopf holonomy. Along such a period the endpoints
of a horizontal lift differ by a primitive cube root of unity.
The resulting shift in the Fourier frequencies gives $A\ge A_0$,
and the equality case identifies $L$ as a projective unitary image
of $T$.

To establish the holonomy condition, we estimate $r(L)$, the
modulus of the average Lagrangian phase. In Section~\ref{sec:three}
we weight the positive intersections of $gT$ and $L$ by a function
of their Floer actions and average over $g\in\mathrm{SU}(3)$.
The resulting kinematic formula converts a second moment estimate
for the two actions selected by the Floer filtration into the
lower bound $r(L)>9/11$.

Suppose now that the lift closes along a shortest period, which
we normalize to one. In Section~\ref{sec:loops} we cut the resulting
cylinder along two parallels. Two Euclidean isoperimetric
inequalities, together with the lower bound for $r(L)$, show
that the cylinder has height less than $6/5$. In this range
we use a determinant identity in Section~\ref{sec:localphase}
to obtain $r(L)<9/11$, contradicting the lower bound.

\section{Horizontal lifts and shortest conformal periods}\label{sec:horizontal}

We compute the holonomy group of the Hopf connection over $L$
and use it to define the Lagrangian phase. One shortest period with
nontrivial holonomy suffices for the area bound. For equality
we will use all three shortest directions of a hexagonal lattice.

\subsection{Hopf holonomy and the Lagrangian phase}

Let $\pi_H:\mathbb{S}^5\to \mathbb{CP}^2$ be the Hopf projection. On the unit sphere
in $\CC^3$ the connection form is $\alpha=\operatorname{Im}(Z^*dZ)$,
where $Z^*$ denotes conjugate transpose. For tangent vectors $U,V$
we have $d\alpha(U,V)=2\operatorname{Im}(U^*V)$. The horizontal
space at $Z$ is the Hermitian orthogonal complement of $Z$.
The Hopf projection restricts to an isometry on this space for
our normalization of the Fubini--Study metric. Thus
$d\alpha=2\pi_H^*\omega$.

To compute the induced metric on $T$, take $Z=\frac{1}{\sqrt3}(1,e^{iu},e^{iv})$.
The horizontal parts of $Z_u,Z_v$ are $Z_u-\frac{i}{3}Z$ and
$Z_v-\frac{i}{3}Z$. Their Hermitian Gram matrix is real and equals
$\frac{1}{9}\left(\begin{smallmatrix}2&-1\\-1&2\end{smallmatrix}\right)$.
This verifies that $T$ is Lagrangian and gives
$\Area(T)=(2\pi)^2\frac{\sqrt3}{9}=\frac{4\pi^2}{3\sqrt3}$.

Since $L$ is Lagrangian, the restricted connection is flat.
Let $\gamma$ be a loop on $L$. Choose a spanning disk in $\mathbb{CP}^2$
and a unit lift over that disk. Multiplying the boundary lift
by $e^{i\theta}$ makes it horizontal when $d\theta=-\alpha$ along
the boundary. If the disk has symplectic area $s$, Stokes' theorem
gives the multiplier $\chi(\gamma)=e^{-2is}$. Two choices of
disk differ in symplectic area by an element of $\pi\ZZ$, since
a projective line generates $H_2(\mathbb{CP}^2;\ZZ)$.

The coordinate circle $[e^{it}:1:1]$ on $T$ bounds the disk
$[z:1:1]$, $|z|\le1$. Along the boundary its unit lift has
$\alpha=\frac{1}{3}\,dt$, so the area of this disk is
$\frac{1}{2}\int_0^{2\pi}\frac{1}{3}\,dt=\frac{\pi}{3}$.
Permuting the coordinates gives two more disks of the same area.
In the coordinates $[1:e^{iu}:e^{iv}]$ on $T$, the three
boundary classes are $(-1,-1)$, $(1,0)$ and $(0,1)$. Any two
generate $H_1(T;\ZZ)$. Their images under $\phi$ therefore
generate $H_1(L;\ZZ)$, and the image disks still have area
$\frac{\pi}{3}$. Since the holonomy character factors through
homology, its image is exactly the group $\mu_3$ of cube roots
of unity.

Parallel transport therefore gives a horizontal section $s_L$
of the quotient bundle $\mathbb{S}^5/\mu_3\to \mathbb{CP}^2$ over $L$. We orient
$T$ by its angular coordinates and transport the orientation
to $L$ by $\phi$. At $p\in L$ choose a representative $Z$ of
$s_L(p)$ and a positive orthonormal frame $e_1,e_2$ of $T_pL$.
The horizontal lifts $\widehat e_1,\widehat e_2$ at $Z$ form
a unitary frame with $Z$, since $\omega|_L=0$. We define the
Lagrangian phase and the modulus of its average by
\begin{equation}\label{phase}
 e^{i\beta(p)}=\det_{\CC}(Z,\widehat e_1,\widehat e_2),\qquad
 r(L)=\frac{1}{A}\left|\int_L e^{i\beta}\,dA\right|.
\end{equation}
A change of oriented orthonormal frame has determinant one. Multiplying
$Z$ by $\zeta\in\mu_3$ multiplies all three columns by $\zeta$
and leaves the determinant unchanged. Changing the horizontal
section multiplies the determinant by a constant of modulus one.
Thus $r(L)$ is independent of the section and the orientation. In particular,
$0\le r(L)\le1$.

\subsection{The conformal lattice and a Fourier estimate}

By uniformization, we write the induced
metric as $\rho^2|dz|^2$ on $\CC/(\ZZ+\tau\ZZ)$, with $z=u+iv$.
We choose the conformal coordinates to respect the orientation of $L$.
We take a shortest nonzero lattice vector as the first period
and scale it to one. This vector is primitive. We complete it
to a positive basis and subtract an integer multiple of the first
period from the second. Then $\tau=x+iy$ satisfies
$|x|\le\frac{1}{2}$, $y>0$ and $|\tau|\ge1$, so that
$y\ge\frac{\sqrt3}{2}$. The term \emph{shortest} refers to the
flat conformal lattice throughout the paper.

On the universal cover we choose a horizontal lift
$Z:\CC\to \mathbb{S}^5$ whose class modulo $\mu_3$ agrees with $s_L$.
We identify a lattice period $\lambda$ with the corresponding
loop in $L$. Then
\begin{equation}\label{unitary}
 Z(z+\lambda)=\chi(\lambda)Z(z),\qquad
 \left(Z,\frac{Z_u}{\rho},\frac{Z_v}{\rho}\right)\in\mathrm U(3).
\end{equation}
Indeed, horizontality and $|Z|=1$ give $Z^*Z_u=Z^*Z_v=0$.
Conformality gives $|Z_u|=|Z_v|=\rho$ and
$\operatorname{Re}(Z_u^*Z_v)=0$. The Lagrangian condition gives
$\operatorname{Im}(Z_u^*Z_v)=0$.

We need a one-dimensional estimate in both period directions.
Let $W:[0,1]\to \mathbb{S}^5$ be a smooth horizontal curve
with $W(1)=e^{\frac{2\pi i}{3}}W(0)$. We expand the periodic
function $e^{-\frac{2\pi i}{3}u}W(u)$ in a Fourier series, so that
\[
 W(u)=\sum_{m\in\ZZ}c_m e^{2\pi i(m+\frac{1}{3})u}.
\]
Integrating $|W|^2=1$ and $W^*W'=0$ and applying Parseval's
identity, we obtain
\[
 \sum_m |c_m|^2=1,\qquad
 \sum_m\left(m+\frac{1}{3}\right)|c_m|^2=0.
\]
Since $(m+\frac{1}{3})^2=m(m+1)-\frac{1}{3}(m+\frac{1}{3})+\frac{2}{9}$,
another application of Parseval's identity gives
\begin{equation}\label{one}
 \frac{1}{4\pi^2}\int_0^1|W'|^2\,du
 =\sum_m\left(m+\frac{1}{3}\right)^2|c_m|^2
 =\frac{2}{9}+\sum_m m(m+1)|c_m|^2\ge\frac{2}{9}.
\end{equation}
Equality holds precisely when the only possible frequencies are
$\frac{1}{3}$ and $-\frac{2}{3}$. Reversing the curve negates
these frequencies and gives the analogous statement for the
inverse multiplier. In particular, parametrizing a regular curve
at constant speed gives
\begin{equation}\label{eq:horizontal-length}
 \operatorname{Length}(W)\ge\frac{2\pi\sqrt2}{3}
 \qquad\text{if } W(1)=\zeta W(0),\quad \zeta\in\mu_3\setminus\{1\}.
\end{equation}

\subsection{The area bound and its equality case}

\begin{proposition}\label{prop:fourier}
If $\chi(1)\ne1$, then $A\ge A_0$. If $A=A_0$ and every
shortest period has nontrivial holonomy, then $L$ is a
projective unitary image of $T$.
\end{proposition}

\begin{proof}
For each fixed $v$, we apply \eqref{one} to $u\mapsto Z(u,v)$,
reversing the direction if necessary. The rectangle
$[0,1]\times[0,y]$ is a fundamental domain with a shift of $x$
along the horizontal edges. Since $|Z_u|^2=\rho^2$, we obtain
\begin{equation}\label{short}
 A=\int_0^y\!\!\int_0^1|Z_u|^2\,du\,dv
 \ge\frac{8\pi^2}{9}y\ge\frac{4\pi^2}{3\sqrt3}=A_0.
\end{equation}

Suppose now that $A=A_0$ and that every shortest period has
nontrivial holonomy. By \eqref{short}, $y=\frac{\sqrt3}{2}$
and $|x|=\frac{1}{2}$. Choose a basis $a,b$ of unit periods
making an angle of $\frac{\pi}{3}$. Then $b-a$ also has length
one. Reversing both periods if necessary, we may suppose
$\chi(a)=\zeta=e^{\frac{2\pi i}{3}}$. Since $\chi(b)$ and $\chi(b-a)$
are both nontrivial, we have $\chi(b)=\zeta^{-1}$ and
$\chi(b-a)=\zeta$.

In the coordinates $z=sa+tb$ we expand
\[
 Z=\sum_{p,q} C_{pq}e^{2\pi i(ps+qt)},\qquad
 p\in\ZZ+\frac{1}{3},\quad q\in\ZZ-\frac{1}{3}.
\]
The weights $|C_{pq}|^2$ sum to one. With respect to these
weights each of the three frequencies $\xi=p,q,q-p$ satisfies
\[
 \mathbb E\xi=0,\qquad \mathbb E\xi^2=\frac{2}{9}.
\]
Indeed, the derivative of $Z$ in each of the unit directions
$a,b,b-a$ is Hermitian orthogonal to $Z$ and has norm $\rho$.
The Jacobian of the change of variables has absolute value
$\frac{\sqrt3}{2}$, so $\int_{[0,1]^2}\rho^2\,ds\,dt
=\frac{2A_0}{\sqrt3}=\frac{8\pi^2}{9}$. Parseval's identity
now gives both moments.

Thus equality holds in the moment estimate \eqref{one} in all
three directions. It gives $p,q-p\in\{\frac{1}{3},-\frac{2}{3}\}$
and $q\in\{-\frac{1}{3},\frac{2}{3}\}$. Hence the frequencies are
\[
 \left(\frac{1}{3},-\frac{1}{3}\right),\qquad
 \left(-\frac{2}{3},-\frac{1}{3}\right),\qquad
 \left(\frac{1}{3},\frac{2}{3}\right).
\]
The first moments give weight $\frac{1}{3}$ to each frequency.
Each nonzero difference occurs once, so $|Z|^2=1$ gives pairwise
orthogonality of the coefficient vectors. After a unitary change
of coordinates, we divide out the common phase of the first
component. The projection is
$[1:e^{-2\pi i s}:e^{2\pi i t}]$, which parametrizes all of $T$.
\end{proof}

\section{A lower bound for the average phase}\label{sec:three}

In this section we make no assumption on the holonomy along the
shortest period. We prove the following estimate for the quantity
$r(L)$ defined in \eqref{phase}.

\begin{theorem}\label{thm:phasefloor}
If $A\le A_0$, then $r(L)>\frac{9}{11}$.
\end{theorem}

The proof uses two kinds of information about the Floer action.
First, the action filtration in degree one selects two positive
intersections of $gT$ with $L$ for almost every $g\in\mathrm{SU}(3)$.
We estimate the second moment of their real action values about
a common mean. Second, the action modulo $\frac{\pi}{3}$ determines
the relative position of the two Hopf lifts. A weighted kinematic
formula converts the moment estimate into a bound for $r(L)$.

\subsection{The action filtration in degree one}

Let $G=\mathrm{SU}(3)$ with Haar probability $dg$ and metric
$|iC|^2=\operatorname{tr}(C^2)$ for traceless Hermitian $C$.
Let $D$ be the diagonal maximal torus and $R$ the permutation
matrix of a three-cycle. Fix a Hamiltonian path $\phi_t$ from the
identity to $\phi$. Given $g\in G$, choose a path $g_t$ from the
identity to $g$ in $G$. We use the Hamiltonian path $F_t=\phi_t^{-1}g_t$.

We normalize each Hamiltonian to have zero integral on $\mathbb{CP}^2$ at
each time and use the convention $\iota_{X_H}\omega=-dH$. Let $H$ generate $F_t$.
A Hamiltonian chord from $T$ to itself has the form $x(t)=F_t(x(0))$ with
$x(0),x(1)\in T$. Its starting point satisfies
$gx(0)=\phi(x(1))$, giving the correspondence with $gT\cap L$.
To cap a chord we return from $x(1)$ to $x(0)$ along $T$ and
span the resulting loop by a disk in $\mathbb{CP}^2$. Such a disk exists
because $\mathbb{CP}^2$ is simply connected. We use the action
\[
 \mathcal A_H(x,u)=\int_0^1H_t(x(t))\,dt-\int u^*\omega,
\]
where the positive boundary of $u$ follows $x$ and then the
return arc. We write $\mathcal A$ when the chord and its cap
are understood.

The torus $T$ is monotone with minimal
Maslov number two. More explicitly, the coordinate
disks in Section~\ref{sec:horizontal} have Maslov index two
\cite[proof of Proposition~3.1]{Cho} and symplectic area $\frac{\pi}{3}$.
Their boundaries generate $\pi_1(T)$. The class of a projective
line has area $\pi$ and relative Maslov index six, twice its
first Chern number. The homotopy sequence of the pair $(\mathbb{CP}^2,T)$
therefore gives $\int u^*\omega=\frac{\pi}{6}\mu(u)$ for every
relative disk $u$ of Maslov index $\mu(u)$.

We identify two caps of a chord if their difference has zero
symplectic area, or equivalently zero Maslov index. We use the
quotient construction of Leclercq and Zapolsky
\cite[Sections~2.6.1 and~2.6.3]{LZ} over $\FF_2$. The resulting
coefficient ring is the Laurent polynomial ring over $\FF_2$ in
one variable of degree $-2$. Multiplication by this variable
recaps a chord by a disk of Maslov index two. It decreases the
action by $\frac{\pi}{3}$ and the homological grading by two
\cite[p.~13, footnote~6]{LZ}.

Set $V=H_1(T;\FF_2)$. The Piunikhin--Salamon--Schwarz
(PSS) isomorphism \cite[Section~2.4]{LZ} gives
\[
 HF_1(T,H)\simeq QH_1(T)\simeq V\cong\FF_2^2.
\]
The second isomorphism is canonical in this degree. The Clifford
torus is wide by the computations of Cho \cite{Cho} and Biran and
Cornea \cite[Theorem~2.3.2 and Remark~2.3.3]{BC}. Thus the
Maslov spectral sequence collapses at its first page.
Only ordinary homology in degree one
with recapping exponent zero contributes to total degree one
\cite[Proposition~4.5.1 and Section~6.2, (49)]{BC}. Consequently
a symplectomorphism preserving $T$ acts on $V$ by the ordinary
map on homology \cite[Proposition~4.3.1]{BC},
\cite[Section~2.9]{LZ}.

For $a\in V\setminus\{0\}$ let $c_a(g)$ be the spectral invariant
of $a$ for the normalized path $F_t$. For transverse intersections,
let $CF^{<s}$ denote the subcomplex generated
by capped chords of action less than $s$. Under the identification
with $V$ we have
\[
 c_a(g)=\inf\left\{s\in\RR:\
 a\in\operatorname{im}\big(H_1(CF^{<s})\longrightarrow HF_1(T,H)\big)
 \right\}.
\]
Each graded piece of the complex is finite dimensional, since
each chord has at most one cap of a given degree in our quotient.
The image in $V$ can grow only when a degree-one generator enters
the filtration. Thus some such generator has action $c_a(g)$.
For degenerate data we use the continuous extension in \cite[Section~3]{LZ}.
These numbers are independent of the choice of $g_t$ by simple
connectivity of $G$ and fixed-endpoint homotopy invariance
\cite[Proposition~3, Section~3.4]{LZ}. They are
Lipschitz functions on $G$ by the continuation estimate
\cite[Theorem~33]{LZ}. To see the Lipschitz constant, compare $g$ with $\exp(iC)g$.
We may first follow $F_t$ and then append the path
$\phi^{-1}\exp(itC)\phi$ acting on the left. Indeed, one can
reparametrize $\phi_t$ and $g_t$ to finish in the first half
of the interval and move from $g$ to $\exp(iC)g$ in the second
half. The normalized Hamiltonian of $\exp(itC)$ at $[Y]$ is
$\frac{1}{2}Y^*CY$ for $|Y|=1$. This follows from
$\alpha(iCY)=Y^*CY$, $d\alpha=2\pi_H^*\omega$ and $\tr C=0$.
Conjugation preserves its extrema. Comparing the appended path
with the constant path therefore gives
\[
 |c_a(\exp(iC)g)-c_a(g)|\le\frac{1}{2}\|C\|_{\mathrm{op}}.
\]

Write $h(g)=\max_{a\ne0}c_a(g)$ and $l(g)=\min_{a\ne0}c_a(g)$.
The multiset of the three values is $\{h,h,l\}$. At each level
the classes represented below it form a subspace of $V$. If
$l<h$, this subspace has dimension one between the two levels
and hence contains exactly one nonzero element. The other two
classes enter together at $h$. The assertion is immediate for
$l=h$ and extends to degenerate data by continuity.

\subsection{The action and the Hopf lift}

We first record how the action determines a rotation in the Hopf
fiber. Let $s_T$ be the section of $\mathbb{S}^5/\mu_3$ over $T$ for which
the product of the three coordinates of a unit representative is
positive real. The angular differentials sum to zero on this
section, so it is horizontal.

Let $\psi_t$ be a Hamiltonian isotopy starting at the identity,
with normalized Hamiltonian $H_t$. To lift it to $\mathbb{S}^5$, we add
$2H_t([Z])iZ$ to the horizontal lift of $X_{H_t}$. By Cartan's
formula the Lie derivative of $\alpha$ along this vector field is
$2\pi_H^*(\iota_{X_{H_t}}\omega+dH_t)=0$. The resulting lift
$\widehat\psi_t$ thus preserves the connection and descends to
$\mathbb{S}^5/\mu_3$. For a chord $\psi_t x$ with $x,\psi_1x\in T$,
\begin{equation}\label{eq:lift-action}
 \widehat\psi_1s_T(x)=e^{2i\mathcal A}s_T(\psi_1x)
 \quad\text{in }\mathbb{S}^5/\mu_3.
\end{equation}
Indeed, the vertical velocity contributes twice the Hamiltonian
integral to the angle. The holonomy around the capped loop
contributes minus twice its symplectic area, and the return arc
preserves $s_T$. The rotation in \eqref{eq:lift-action} therefore
determines $\mathcal A$ modulo $\frac{\pi}{3}$.

These lifts respect composition. If a second isotopy has
normalized Hamiltonian $J_t$, its composition on the left by
$\psi_t$ has normalized Hamiltonian $H_t+J_t\circ\psi_t^{-1}$.
Since $\widehat\psi_t$ preserves $\alpha$, the angular velocity of the
composite lift is $2(H_t+J_t\circ\psi_t^{-1})$. For a path in $G$, the
matrices themselves give the lift by
the formula for the Hamiltonian of $\exp(itC)$ above.

Since $r(L)$ is independent of the horizontal section, we may
take $s_L=\widehat\phi_1\circ s_T\circ\phi^{-1}$. The
lift of $F_t$ at time one is $\widehat\phi_1^{-1}g$. For $x\in T$
and $y=gx\in L$, equation \eqref{eq:lift-action} becomes
\begin{equation}\label{eq:mixedphase}
 g s_T(x)=e^{2i\mathcal A}s_L(y)\quad\text{in }\mathbb{S}^5/\mu_3.
\end{equation}
In particular $6\mathcal A$ is well defined modulo $2\pi$.
The phase $e^{i\beta_T}$ of $s_T$ is constant, since $D$ acts
transitively on $T$, preserves its orientation and $s_T$, and
has determinant one.

\subsection{The cyclic action on the three classes}

Right multiplication by $D$ or $R$ leaves $gT$ unchanged. We
determine how these operations affect the individual spectral
invariants.

\begin{lemma}\label{lem:cyclic}
For every $a\in V\setminus\{0\}$, $\delta\in D$ and $g\in G$,
we have $c_a(g\delta)=c_a(g)$ and $c_{R_*a}(gR)=c_a(g)$.
The map $R_*$ cycles the three nonzero elements of $V$.
\end{lemma}

\begin{proof}
For almost every $g$, the intersection $gT\cap L$ is transverse.
Indeed, $(g,x)\mapsto gx$ is a submersion. We apply Sard's theorem
to the projection of
$\{(g,x)\in G\times T\mid gx\in L\}$ onto $G$. Fix such a $g$.

For $d\in D$, the chord for $g$ starting at $x$ corresponds
to the chord for $gd$ starting at $d^{-1}x$,
with the same endpoint in $T$. Since $d\,s_T(d^{-1}x)=s_T(x)$,
equation \eqref{eq:mixedphase} gives the same action residues. By
spectrality each continuous function $d\mapsto c_a(gd)$ takes
values in a fixed finite union of translates of $\frac{\pi}{3}\ZZ$.
Since $D$ is connected, this function is constant. Continuity
in $g$ now gives the first assertion for all $g$.

We prove the cyclic identity in three steps.

\smallskip
\noindent\emph{Step 1. Construct a filtered chain isomorphism.}
Let $R_t$ be the one-parameter group of real rotations around
$(1,1,1)$ with $R_1=R$, and set
\[
 b_t=R_t R^{-1},\qquad v=[1:1:1],\qquad \Lambda=T_vT.
\]
The endpoints $b_0=R^{-1}$ and $b_1=I$ preserve $T$. Every
$b_t$ fixes $v$, and $db_t(v)$ preserves $\Lambda$. In fact,
in the complex orthogonal complement of $(1,1,1)$ the tangent
plane of $T$ is the purely imaginary part of this complement.
The infinitesimal rotation annihilates $(1,1,1)$, so the
normalized Hamiltonian $K_t$ of $b_t$ satisfies $K_t(v)=0$.

We represent a cap of $x$ by a square $u:[0,1]^2\to \mathbb{CP}^2$ with
\[
 u(0,t)=v,\qquad u(1,t)=x(t),\qquad u(s,0),u(s,1)\in T.
\]
Any cap has such a representative. On its return arc one may
insert a path in $T$ to $v$ and the reverse path, and then
collapse the left edge of the square to $v$. This modification
changes neither area nor Maslov index. By reparametrizing $s$
we take the cap constant on a collar of the left edge.
Since every $b_t$ fixes $v$, the following transformation
preserves this collar. We set
\begin{equation}\label{squaremap}
 x'(t)=b_t x(t),\qquad u'(s,t)=b_t u(s,t).
\end{equation}
It respects all four boundary conditions. We check the action
and grading, including independence of the cap representative.

For the moment let $(H,J)$ be any regular Floer data, with
$H$ normalized and $F_t$ its flow. We return to
$F_t=\phi_t^{-1}g_t$ at the end of the proof. The transformed
Hamiltonian and flow are
\[
 H'_t=K_t+H_t\circ b_t^{-1},\qquad F'_t=b_tF_t b_0^{-1}.
\]
With the orientation $ds\wedge dt$ we compute
\begin{align*}
 \omega(u'_s,u'_t)
 &=\omega(u_s,u_t)+\omega(u'_s,X_{K_t}(u'))\\
 &=\omega(u_s,u_t)+\partial_s(K_t(u')).
\end{align*}
The change in the area of the cap is therefore
$\int_0^1(K_t(x'(t))-K_t(v))\,dt$, exactly the change in the
Hamiltonian term. Thus the actions agree. In particular caps
of equal area go to caps of equal area. Monotonicity identifies
these equivalence classes with the Maslov zero quotient.

To check the grading, we choose unitary frames $E(s,t):T_v\mathbb{CP}^2\to T_{u(s,t)}\mathbb{CP}^2$
that equal the identity along $s=0$ and take $\Lambda$ to
the tangent planes of $T$ on $t=0,1$. Such frames exist by first
choosing them on the three indicated edges, onto which the
square retracts. On the new cap we use
\[
 E'(s,t)=db_t(u(s,t)) E(s,t) db_t(v)^{-1}.
\]
These frames again equal the identity along the left edge and
identify the boundary condition on the horizontal edges with
$\Lambda$. On the chord edge the path of planes used for the
relative Maslov index is
\[
 \Lambda_x(t)=E(1,t)^{-1}dF_t(x(0))T_{x(0)}T.
\]
Since $db_0$ takes $T_{x(0)}T$ onto $T_{x'(0)}T$, the corresponding
path for $x'$ is $db_t(v)\Lambda_x(t)$. The index of a pair is
invariant under a simultaneous symplectic change of frame
\cite[Theorem~3.1]{RS}. As $db_t(v)\Lambda=\Lambda$, we obtain
\[
 \mu_{\rm RS}\big(db_t(v)\Lambda_x(t),\Lambda\big)
 =\mu_{\rm RS}\big(\Lambda_x(t),\Lambda\big).
\]
The initial planes coincide and the terminal planes are
transverse in both pairs. The same grading convention therefore
gives equal degrees for the two capped chords.

Finally, applying $b_t$ to a Floer strip and pushing forward
the almost complex structures identifies the strip equations.
For instance, with $w'=b_t w$ and $J'_t=(b_t)_*J_t$,
\[
 \partial_s w'+J'_t(w')(\partial_t w'-X_{H'_t}(w'))
 =db_t(w)\big(\partial_s w+J_t(w)(\partial_t w-X_{H_t}(w))\big).
\]
This identity also intertwines the linearized operators, so
regularity is preserved. The cap transformation commutes with
gluing a strip along the chord edge. Using $b_t^{-1}$ for the
inverse, we obtain a filtration-preserving chain isomorphism
of degree zero in the Maslov zero quotient,
\[
 B_H:CF(T,H,J)\longrightarrow CF(T,H',J').
\]
For continuation data the same strip identity holds because
$b_t$ is independent of $s$. Write $\Phi_{10}$ for continuation
from data $0$ to data $1$ on homology and $\Phi'_{10}$ for
continuation between the transformed data. Then
\[
 \Phi'_{10}(B_{H_0})_*=(B_{H_1})_*\Phi_{10}.
\]
The degree-one PSS maps $\mathcal P_H:V\to HF_1(T,H,J)$ satisfy
$\mathcal P_{H_1}=\Phi_{10}\mathcal P_{H_0}$ by
\cite[Section~2.4]{LZ}. Hence
\[
 U=\mathcal P_{H'}^{-1}(B_H)_*\mathcal P_H
 \quad\text{on } V
\]
is independent of the initial data. The construction also
applies to $b_{1-t}$ and to the constant path $R$. Under
composition the transformations act pointwise on the whole
square, so no recapping occurs.

\smallskip
\noindent\emph{Step 2. Identify the induced map on $V$.}
Applying the constant transformation $R$ to the chord and the cap
induces $R_*$ on $V$ by the naturality of the degree-one
identification
\cite[Section~2.9]{LZ}, \cite[Proposition~4.3.1]{BC}.
The three coordinate circles have classes
$(1,0),(0,1),(1,1)$ in the angular basis over $\FF_2$, and
$R$ permutes them cyclically. The map $R_*$ commutes with $U$, since the paths
commute pointwise and both lifts fix the constant cap at $v$.
The centralizer of $R_*$ in $\mathrm{GL}_2(\FF_2)\simeq S_3$
consists of its three powers.

We determine which power occurs by reversing the strips. Let
$W$ denote the automorphism induced by $t\mapsto b_{1-t}$. For
$\bar H_t=-H_{1-t}$ and $\bar J_t=J_{1-t}$, reversal sends
\[
 (x(t),u(s,t))\longmapsto (x(1-t),u(s,1-t)).
\]
It changes the action to its negative and the degree $k$ to
$2-k$ by Floer duality \cite[Section~2.5, (7)--(9)]{LZ}.
The orientation local system in this duality is trivial over
$\FF_2$. The area difference of two caps changes sign, so
reversal descends to our quotient. Pair each generator with its reverse
over $\FF_2$ and with no other generator. This gives a perfect
pairing in complementary degrees, since each graded piece is
finite dimensional. The change $w(s,t)\mapsto w(-s,1-t)$
transposes the differential. Applied to a continuation strip
it transposes continuation, with the reversed data
$-H_{-s,1-t},J_{-s,1-t}$. Thus the induced pairing on homology
is perfect and independent of the data under continuation.
In degree one the PSS maps therefore give a fixed nondegenerate
pairing on $V$,
\[
 \langle a,b\rangle
 =\langle\mathcal P_H a,\mathcal P_{\bar H} b\rangle_{H,\bar H}.
\]

The reverse of $b_t x(t)$ is $b_{1-t}x(1-t)$, and the same
identity holds on the cap. Indeed, $\overline{H'}_t
=-K_{1-t}+\bar H_t\circ b_{1-t}^{-1}$ is precisely the
transformed Hamiltonian for the reverse path. Hence
\[
 \langle Ua,Wb\rangle=\langle a,b\rangle,\qquad
 \langle R_*a,R_*b\rangle=\langle a,b\rangle,
\]
where the second identity follows by taking the constant
transformation $R$. Every power of $R_*$ preserves the pairing,
so $\langle Ua,Wb\rangle=\langle Ua,Ub\rangle$ for all $a,b$.
Nondegeneracy gives $W=U$. Finally $b_t b_{1-t}=R^{-1}$,
including on the cap. Hence $U^2=UW=R_*^{-1}$. In the cyclic
group of order three this gives $U=R_*$.

\smallskip
\noindent\emph{Step 3. Compare the paths for $g$ and $gR$.}
Take $F_t=\phi_t^{-1}g_t$. The transformed flow
$R_t R^{-1}F_t R$ is homotopic with
fixed endpoints to $F_t R_t$ via the paths
\[
 R_t R_{1-s+st}^{-1} F_t R_{1-s+st},\qquad 0\le s\le1.
\]
At $t=0$ and $t=1$ the displayed expressions are respectively
the identity and $F_1R$ for every $s$. Since
$F_t R_t=\phi_t^{-1}(g_tR_t)$, the terminal path of the homotopy
is the one used at $gR$. Homotopy
invariance for normalized Hamiltonians \cite[Proposition~3]{LZ}
now gives $c_{Ua}(gR)=c_a(g)$ for transverse $g$ and then for all
$g$ by continuity.
\end{proof}

\subsection{The two positive intersections selected by the filtration}

We next show that $h$ and $l$ are distinct for almost every $g$
and compute their gradients. We use the complex orientation of
$\mathbb{CP}^2$ and the orientations of $gT$ and $L$ induced from $T$.

We first check that every degree-one chord gives a positive
intersection of the ordered pair $(gT,L)$. Use a unitary frame
along the cap that identifies the oriented tangent planes on
the return arc with the standard oriented $\RR^2\subset\CC^2$.
An oriented Lagrangian plane transverse to $\RR^2$ is a graph
over $i\RR^2$ of a symmetric map, with either orientation.
Thus the transverse set has two components. Join the endpoints of two
paths in the same component by a path of transverse planes.
This joining path contributes zero to the relative index. The
resulting loop of oriented Lagrangian planes has even Maslov
index, since it is measured by the winding of the squared
determinant of an oriented unitary frame \cite[Remark~2.6]{RS}.
Thus the parity of the grading depends only on the component. We distinguish the
two components by pulling back a $C^2$-small Morse function on
$T$ to a Weinstein neighborhood. In
cotangent coordinates the tangent plane of the deformed torus
is the graph of the Hessian at a critical point, up to the sign
of the fiber coordinate. This sign has no effect on a $2\times2$ determinant.
The local intersection sign is
$-\operatorname{sgn}\det\operatorname{Hess}(H|_T)$, since the
order $(e_1,e_2,ie_1,ie_2)$ differs from the complex orientation
by one interchange. The homological grading agrees with the
Morse index \cite[p.~13, footnote~6]{LZ}.
At a saddle the determinant is negative, whereas at a maximum
or a minimum it is positive. Thus odd degree corresponds to positive intersection
for $(F_1T,T)$. Applying $\phi$ to both planes gives the same
sign for $(gT,L)$.

Near a transverse intersection the implicit function theorem gives
a smooth branch of intersection points. Choose the paths $g_t$
smoothly in this neighborhood and continue the cap along the
branch. We denote the action along $g_s=\exp(isC)g$ by $\mathcal A_s$. Let $X_s,Y_s$
be local representatives of the horizontal sections at $x_s\in T$
and $y_s=g_s x_s\in L$. After multiplying one representative
by a fixed cube root of unity, \eqref{eq:mixedphase} becomes
$g_sX_s=e^{2i\mathcal A_s}Y_s$. We differentiate and evaluate
$\alpha$ on the two sides. Since $g_s$ preserves $\alpha$, we get
\[
 Y_s^*CY_s+\alpha(\dot X_s)=2\mathcal A'_s+\alpha(\dot Y_s).
\]
Both connection terms vanish by horizontality. Hence
\begin{equation}\label{eq:carrierderivative}
 \left.\frac{d}{ds}\right|_{s=0}\mathcal A(\exp(isC)g)
 =\frac{1}{2}Y^*CY,\qquad y=[Y],\quad |Y|=1.
\end{equation}
This calculation does not depend on the continued cap, since two
choices differ in action by a locally constant multiple of $\frac{\pi}{3}$.

Distinct points give distinct differentials. Indeed, the rank-one
orthogonal projection $P_y=YY^*$ determines $y$, and the difference
of two such projections is traceless. The coincidence set of the
actions of any two distinct branches is therefore a hypersurface
where it is nonempty. Near a transverse $g$ there are only finitely
many degree-one branches. Taking a countable cover, we can exclude
a set of Haar measure zero so that these actions are pairwise
distinct. Each $c_a$ then agrees locally with one branch by
continuity and spectrality.

To see that $h$ and $l$ are distinct, write $I_s$ for the image
of $H_1(CF^{<s})$ in $V$. Choose $a<b$ bracketing just one
degree-one action. The exact sequence of the pair gives
\[
 \dim(I_b/I_a)\le
 \dim H_1(CF^{<b}/CF^{<a})\le1 .
\]
Indeed, $I_b/I_a$ is a quotient of the cokernel of
$H_1(CF^{<a})\to H_1(CF^{<b})$, and this cokernel injects
into relative homology. The quotient complex has just one
generator in degree one, even if other degrees occur at the
same level. Since $\dim I_s$ increases from zero to two, there
must be two distinct jumps. Thus $h$ and $l$ select distinct
positive intersections almost everywhere.

Let $y_h=[Y_h]$ and $y_l=[Y_l]$ be the selected points, with unit
representatives. Using tangent vectors of the form $iCg$, we
identify gradients with traceless Hermitian matrices.
In the trace metric the functional in
\eqref{eq:carrierderivative} corresponds to the traceless
Hermitian matrix $\frac{1}{2}(P_y-\frac{I}{3})$. Using
$P_y^2=P_y$, $\tr P_y=1$ and
$\tr(P_{y_h}P_{y_l})=|Y_h^*Y_l|^2$, we obtain
\begin{equation}\label{eq:carrierenergy}
 |\nabla h|^2=|\nabla l|^2=\frac{1}{6},\qquad
 |\nabla(h-l)|^2=\frac{1}{2}(1-|Y_h^*Y_l|^2)\le\frac{1}{2}.
\end{equation}

\subsection{The second moment of the two actions}

By Lemma~\ref{lem:cyclic}, $h+l$ is invariant under right multiplication
by $D$ and $R$. By the Peter--Weyl theorem, we need only consider
irreducible representations admitting a nonzero vector fixed by both
$D$ and $R$.

For highest weight $(p,q)$, a central element $\zeta I$ acts by
$\zeta^{p+2q}$, so $p\equiv q\pmod 3$. In the trace metric, the
Casimir formula \cite[Section~2, (2.5)]{Lauret} gives the eigenvalue
\[
 \frac{2}{3}\big(p^2+pq+q^2+3p+3q\big).
\]
Under this congruence, the only positive eigenvalue below twelve is six,
corresponding to the adjoint representation $(1,1)$. Its $D$-fixed
subspace consists of traceless diagonal matrices, among which only
zero is fixed by $R$. Hence the spectral gap of $-\Delta_G$ on this
space of invariant functions is at least twelve.

Put $d=h-l$ and let $\bar c=3\int_G(h+l)\,dg$, the mean of the
two actions $6h$ and $6l$ with equal weights. We have
$6h-\bar c=3(h+l)-\bar c+3d$ and
$6l-\bar c=3(h+l)-\bar c-3d$. Moreover, \eqref{eq:carrierenergy}
gives $|\nabla(h+l)|^2=\frac{2}{3}-|\nabla d|^2$. Applying the
Poincar\'e inequality to $h+l$, we obtain
\begin{align}
 &\frac{1}{2}\int_G\big((6h-\bar c)^2+(6l-\bar c)^2\big)\,dg
 \notag\\
 &\quad=\int_G\big(3(h+l)-\bar c\big)^2\,dg+9\int_G d^2\,dg
 \notag\\
 &\quad\le \frac{1}{2}-\frac{3}{4}\int_G|\nabla d|^2\,dg
                   +9\int_G d^2\,dg.
 \label{eq:selectedvariance}
\end{align}
The last term involves $d^2$, whereas the Poincar\'e inequality
controls only the variance of $d$. To estimate its full second
moment we use the cyclic action on the three classes.

\subsection{A Dirichlet eigenvalue bound for the action difference}

To bound $\int_G d^2\,dg$, we restrict the three spectral
invariants to the cosets $gK$, where $K$ is the centralizer
of $R$ in $G$. Since $R$ has three distinct eigenvalues,
$K$ is a maximal torus. Its Lie algebra
$\mathfrak k$ consists of the traceless skew-Hermitian matrices
commuting with $R$. Conjugation by $R$ cycles the diagonal
entries, so each member of $\mathfrak k$ has zero diagonal.

We use the flat metric on $\Sigma=K/\mu_3$ induced by the trace
metric. In eigenangle coordinates its period lattice in the plane
perpendicular to $(1,1,1)$ is
$2\pi\operatorname{pr}_{(1,1,1)^\perp}\ZZ^3$. Indeed, the
three angles must agree modulo $2\pi$ and have sum zero.
The projections of the first two coordinate vectors give a basis
before scaling, with squared lengths $\frac{2}{3}$ and inner product
$-\frac{1}{3}$. Thus
\[
 |\Sigma|=\frac{4\pi^2}{\sqrt3},\qquad
 \operatorname{sys}(\Sigma)=2\pi\sqrt{\frac{2}{3}},\qquad
 \frac{|\Sigma|}{3}<\frac{\operatorname{sys}(\Sigma)^2}{\pi}.
\]
Here the systole is the length of a shortest noncontractible loop.
The minimum follows from $m^2-mn+n^2\ge1$ for nonzero integer
pairs $(m,n)$.

We need the following Faber--Krahn bound on $\Sigma$.

\begin{lemma}\label{lem:smallset}
Let $f\ge0$ be Lipschitz on $\Sigma$, with
$|\{f>0\}|\le\frac{|\Sigma|}{3}$. Then
\[
 \int_\Sigma|\nabla f|^2\ge
 \frac{3\pi\lambda}{|\Sigma|}\int_\Sigma f^2,
 \qquad \lambda=\frac{52}{9}.
\]
\end{lemma}

\begin{proof}
We first check the planar isoperimetric inequality for a smooth
region $U$ of area at most $\frac{|\Sigma|}{3}$. If a boundary component
is essential, it has nonzero homology on the torus. There must be
at least two such components since their oriented sum vanishes
in homology. Consequently
$|\partial U|^2\ge4\operatorname{sys}(\Sigma)^2\ge4\pi |U|$.
Otherwise each boundary component bounds a disk that lifts
isometrically to a planar region. The outermost disks are disjoint.
Their exterior is connected, hence the disks cover either $U$
or its complement, up to the boundary. Their total area is at
least $|U|$. If the outermost disks are $D_i$, the planar isoperimetric
inequality yields
\[
 |\partial U|^2\ge\sum_i|\partial D_i|^2
                 \ge4\pi\sum_i|D_i|\ge4\pi|U|.
\]

Now let $U$ be connected and let $u>0$ be its first Dirichlet
eigenfunction. We apply Schwarz symmetrization as in the proof
of the Faber--Krahn inequality. Write
$m(s)=|\{u>s\}|$. Since $\Delta u=-\lambda_1(U)u<0$, at each
interior critical point some first derivative of $u$ has nonzero
gradient. Thus the critical set is locally contained in a smooth
curve and has area zero. By coarea,
$m$ is absolutely continuous and
$-m'(s)=\int_{\{u=s\}}|\nabla u|^{-1}\,d\ell$ for almost every
$s\in(0,\max u)$. Applying the perimeter bound to these superlevel
sets and using Cauchy--Schwarz gives
\[
 4\pi m(s)\le|\partial\{u>s\}|^2
 \le -m'(s)\int_{\{u=s\}}|\nabla u|\,d\ell .
\]
By the divergence theorem the last integral equals
$\lambda_1(U)\int_{\{u>s\}}u\le\lambda_1(U)m(s)\max u$.
Hence $-m'$ is bounded below by a positive constant and $m^{-1}$
is Lipschitz. On the planar disk $B$ of area $|U|$, the radial
function $u^*(r)=m^{-1}(\pi r^2)$ vanishes on the boundary and
has the same distribution as $u$. Substitution and coarea give
\[
 \int_B|\nabla u^*|^2
 =4\pi\int_0^{\max u}\frac{m(s)}{-m'(s)}\,ds
 \le\int_U|\nabla u|^2.
\]
Since the $L^2$ norms agree, the Rayleigh quotient gives
$\lambda_1(U)\ge\lambda_1(B)=\pi j_{0,1}^2/|U|$, where $j_{0,1}$
is the first positive zero of $J_0$.

For $0\le x\le\sqrt\lambda$, put $z=x^2/4\le13/9$. The
alternating tail of the Bessel series starting at $j=6$
has decreasing terms in absolute value. Hence
\[
 J_0(x)\ge P(z):=\sum_{j=0}^5\frac{(-z)^j}{(j!)^2}
 \ge P(13/9)>0.
\]
Indeed $P'(z)\le-1+z/2<0$, and grouping the last two terms gives
$9^4P(13/9)=-43+(13^2/4!)^2(1-13/225)>0$.
Thus $j_{0,1}^2>\lambda$.

Finally, for $\epsilon>0$ the support of $f_\epsilon=(f-\epsilon)_+$
is compactly contained in $\{f>0\}$. Enclose it in a smooth open
set contained in $\{f>0\}$ by taking a regular level of a smooth
cutoff. Applying the eigenvalue bound on each component gives
\[
 \int_\Sigma|\nabla f|^2\ge\int_\Sigma|\nabla f_\epsilon|^2
 \ge\frac{3\pi\lambda}{|\Sigma|}\int_\Sigma f_\epsilon^2.
\]
Letting $\epsilon\downarrow0$ proves the claim.
\end{proof}

Fix $g\in G$ and one nonzero $a\in V$. For $k\in K$ put
\[
 f_j(k)=h(gk)-c_a(gkR^j),\qquad j=0,1,2.
\]
Since the center lies in $D$, these functions descend to $\Sigma$.
By Lemma~\ref{lem:cyclic} their unordered values are exactly
$d(gk),0,0$. Their positivity sets are disjoint, and translation
by $R$ permutes them transitively. Each thus occupies at most
one third of $\Sigma$. Moreover
\[
 \sum_j f_j^2=d(gk)^2,\qquad
 \sum_j|\nabla_\Sigma f_j|^2=|\nabla_\Sigma d(gk)|^2
 \quad\text{almost everywhere}.
\]
For the gradient identity use $\sum_j f_j=d(gk)$ and the
vanishing of the gradient of each $f_j$ almost everywhere on
its zero set.

For the projection calculation it is convenient to use tangent
vectors $gX$ in place of $Xg$. The trace metric is bi-invariant,
so this change preserves all the gradient norms.
For almost every $(g,k)$ the gradient of $k\mapsto d(gk)$
is the orthogonal projection of $\nabla d(gk)$ onto
$\mathfrak k$ in these coordinates. Summing the three inequalities
of Lemma~\ref{lem:smallset} and integrating over $g$, we obtain
by Fubini's theorem and right invariance of Haar measure
\[
 \int_G|\operatorname{pr}_{\mathfrak k}\nabla d|^2\,dg
 \ge\frac{3\sqrt3\,\lambda}{4\pi}\int_G d^2\,dg.
\]

We next evaluate the left side. Right $D$-invariance gives
$\nabla d(g)\perp\operatorname{Lie}(D)$ and
$\nabla d(g\delta)=\operatorname{Ad}_{\delta^{-1}}\nabla d(g)$
for $\delta\in D$. We may therefore replace the projection in
the quadratic form by its average under conjugation by $D$.
The three real planes corresponding to the off-diagonal entries
$12,23,31$ have distinct rotation
characters up to sign.
Averaging over $D$ eliminates the mixed terms and makes the
quadratic form a scalar multiple of the metric on each plane.
The three scalars are equal
since $R$ normalizes $D$, preserves $\mathfrak k$ and permutes
the planes. The trace is two and the diagonal part is zero, so
the common scalar is $\frac{1}{3}$. Substitution gives
\begin{equation}\label{eq:gapd}
 \int_G d^2\,dg\le \frac{4\pi}{9\sqrt3\,\lambda}\int_G|\nabla d|^2\,dg.
\end{equation}

Combining \eqref{eq:selectedvariance} and \eqref{eq:gapd} and
using $|\nabla d|^2\le\frac{1}{2}$ from \eqref{eq:carrierenergy},
we obtain, with $\lambda=52/9$,
\begin{align}
 &\frac{1}{2}\int_G\big((6h-\bar c)^2+(6l-\bar c)^2\big)\,dg
 \notag\\
 &\quad\le \frac{1}{2}
  +\left(\frac{4\pi}{\sqrt3\,\lambda}-\frac{3}{4}\right)
  \int_G|\nabla d|^2\,dg
  \le\frac{1}{8}+\frac{2\pi}{\sqrt3\,\lambda}=:V_0.
 \label{varfinal}
\end{align}

\subsection{A weighted kinematic formula}

Howard's kinematic formula \cite{Howard} for $gT$ and $L$ reads
\begin{equation}\label{eq:unweighted}
 \int_G\#(gT\cap L)\,dg=\frac{3A_0A}{4\pi^2}.
\end{equation}
Since $\omega|_L=0$, we have $[L]=0$ in $H_2(\mathbb{CP}^2;\ZZ)$.
This rules out a calibration by a closed two-form
and implies that half the intersections are positive for almost
every $g$.

To relate the intersection count to the phase integral, we
weight the positive intersections by a function of the Floer
action. Write $\sum_+$ for the sum over these intersections.
For every continuous $2\pi$-periodic function $f$ we claim that
\begin{align}
 \frac{1}{2}\int_G\sum_+ f(6\mathcal A)\,dg
 &=\frac{3A_0}{16\pi^2}\int_L\int_{-\pi}^{\pi} f(s)
 \left(1+\frac{4}{3}\cos\delta+\frac{1}{3}\cos(2\delta)\right)
 \frac{ds}{2\pi}\,dA_y,\label{eq:positivekin}\\
 &\hspace{25mm}\delta=\beta_T-\beta(y)-s.\notag
\end{align}
Fix $x\in T$ and $y\in L$. On the coset $\{g:gx=y\}$ we use its
invariant probability measure $\nu_{x,y}$. Take oriented orthonormal
frames of $T_xT$ and $T_yL$ as unitary bases of the ambient complex
tangent spaces. The matrix $U$ of $g_*$ in these bases has Haar
distribution on $\mathrm U(2)$. Indeed, at the first coordinate
line the isotropy representation is $B\mapsto(\det B)B$ for
$B\in\mathrm U(2)$. Given $U$, choose a cube root $\sigma$
of $\det U$ and put $B=\sigma^{-1}U$ to see surjectivity.
Let $X,Y$ represent $s_T(x),s_L(y)$, and let $E,E'$ be the
two-column matrices of the corresponding horizontal lifts of the
oriented frames. By \eqref{eq:mixedphase} and equivariance of
horizontal lifting, for some $\zeta\in\mu_3$ we have
\[
 g(X,E)=\zeta e^{2i\mathcal A}(Y,E')
 \begin{pmatrix}1&0\\0&U\end{pmatrix}.
\]
Taking determinants and using $\det g=1$ and $\zeta^3=1$, we get
$\det U=e^{i(\beta_T-\beta(y)-6\mathcal A)}$.

In the real basis $(e'_1,ie'_1,e'_2,ie'_2)$ determined by the
frame at $y$, the signed determinant of the ordered tangent
planes is $-\det\operatorname{Im}U$. Indeed, moving $ie'_1$
past $e'_2$ changes the sign once.

To fix the normalization, we apply the coarea formula
\cite[Section~3.2]{Federer} to the projections of the incidence
manifold $\{(g,x,y)\in G\times T\times L\mid gx=y\}$ onto $G$
and $T\times L$. For every bounded measurable weight $\Psi$ we
obtain
\begin{equation}\label{fullcoarea}
 \int_G\sum_+\Psi(g,x,y)\,dg
 =\frac{1}{\operatorname{Vol}(\mathbb{CP}^2)}
 \int_{T\times L}\int_{gx=y}
 \Psi(g,x,y)(-\det\operatorname{Im}U)_+\,d\nu_{x,y}(g)\,dA_x\,dA_y.
\end{equation}
Here is the Jacobian calculation. In orthonormal frames let
$N$ be the differential of $g\mapsto gx$ on $(\ker d_g(gx))^\perp$,
and let $M$ have columns $(g_*e_1,g_*e_2,-e'_1,-e'_2)$. Then $N$
is invertible. Splitting the group direction into the kernel
and its orthogonal complement, we parametrize the tangent space
of the incidence manifold by
\[
 (k,\xi)\longmapsto (k,-N^{-1}M\xi,\xi),\qquad
 k\in\ker d_g(gx),\quad \xi\in T_{(x,y)}(T\times L).
\]
The common volume factor of this graph cancels in the ratio
of the Jacobians of the projections to $G$ and $T\times L$.
The ratio is $|\det(N^{-1}M)|=|\det M|/|\det N|$. By invariance,
$|\det N|$ and the fiber volume of $g\mapsto gx$ are constant.
Applying coarea to that map gives
\[
 \frac{\operatorname{Vol}\{g:gx=y\}}
      {\operatorname{Vol}(G)|\det N|}
 =\frac{1}{\operatorname{Vol}(\mathbb{CP}^2)}.
\]
Restricting to the points where $\det M>0$ gives the positive
part in \eqref{fullcoarea}.

Fix the argument $\delta$ of $\det U$ in $[-\pi,\pi)$ and write
\[
 U=e^{\frac{i\delta}{2}}
 \begin{pmatrix}u&v\\-\bar v&\bar u\end{pmatrix},
 \qquad |u|^2+|v|^2=1.
\]
Under Haar measure, $\delta$ is uniform and the conditional
law of $(u,v)$ is uniform on $\mathbb{S}^3$, since each determinant fiber
is a translate of $\mathrm{SU}(2)$. The variable
$t=\operatorname{Re}(u^2+v^2)=2((\operatorname{Re}u)^2+
(\operatorname{Re}v)^2)-1$ is uniform on $[-1,1]$.
To see this, write the real and imaginary
parts of $(u,v)$ as two real planar vectors of lengths
$\cos\theta$ and $\sin\theta$, $0\le\theta\le\frac{\pi}{2}$.
The marginal density of $\theta$ is $2\sin\theta\cos\theta$ and
$t=\cos(2\theta)$. Direct multiplication gives
$-\det\operatorname{Im}U=\frac{\cos\delta-t}{2}$.
In particular, for $c=\cos\delta$ the mean positive part
at fixed $\delta$ is
\[
 \frac{1}{4}\int_{-1}^c(c-t)\,dt
 =\frac{(1+c)^2}{8}
 =\frac{3}{16}\left(1+\frac{4}{3}\cos\delta+\frac{1}{3}\cos(2\delta)\right).
\]
Since $\int_{\mathbb{CP}^2}\omega^2=\pi^2$, we have
$\operatorname{Vol}(\mathbb{CP}^2)=\frac{\pi^2}{2}$. We now substitute
$s=\beta_T-\beta(y)-\delta$ modulo $2\pi$ in \eqref{fullcoarea}
and integrate over $x\in T$. This proves \eqref{eq:positivekin}.
In particular the average of the positive part of the signed determinant
is $\frac{3}{16}$. Its negative part has the same average because
$(\delta,t)\mapsto(\delta+\pi,-t)$ preserves the distribution
and reverses the sign. Adding both contributions gives
\eqref{eq:unweighted}.

\begin{proof}[Proof of Theorem~\ref{thm:phasefloor}]
The weight in \eqref{eq:positivekin} has to be periodic, whereas
\eqref{varfinal} controls the real action values. Set $b=2\pi/3$
and extend $f(s)=(b^2-s^2)_+$ from $[-\pi,\pi]$ by $2\pi$-periodicity.
Then $f(s)\ge b^2-s^2$ for all $s\in\RR$. The sine moments vanish
by symmetry. For $u=\pi/\sqrt3$, integration by parts gives
the three cosine moments $m_j=\frac{1}{\pi}\int_0^b(b^2-s^2)\cos(js)\,ds$
needed in \eqref{eq:positivekin},
\[
 m_0=\frac{16u^2}{27},\qquad
 m_1=\frac{2}{3}+\frac{1}{u},\qquad
 m_2=\frac{1}{6}-\frac{1}{8u}.
\]
By \eqref{varfinal} and the selection of two distinct positive
intersections,
\begin{align*}
 b^2-V_0
 &\le\frac{1}{2}\int_G\big(f(6h-\bar c)+f(6l-\bar c)\big)\,dg\\
 &\le\frac{1}{2}\int_G\sum_+ f(6\mathcal A-\bar c)\,dg.
\end{align*}
Apply \eqref{eq:positivekin} to $s\mapsto f(s-\bar c)$ and put
$\theta(y)=\beta_T-\beta(y)-\bar c$. The last integral is
\[
 \frac{3A_0}{16\pi^2}\int_L
 \left(m_0+\frac{4}{3}m_1\cos\theta(y)
             +\frac{1}{3}m_2\cos(2\theta(y))\right)dA_y.
\]
By \eqref{phase}, $\left|\int_L\cos\theta\,dA\right|\le A r(L)$.
All three moments are positive. Since $A\le A_0$ we obtain
\[
 b^2-V_0\le
 \frac{\pi^2}{9}\left(m_0+\frac{4}{3}m_1r(L)+\frac{1}{3}m_2\right).
\]
If $r(L)\le9/11$, multiplying by $9/\pi^2$ and substituting
the moments and $V_0$ gives
\[
 4\le F(u):=\frac{16u^2}{27}+\frac{3}{8u^2}
 +\left(\frac{6}{\lambda}+\frac{12}{11}-\frac{1}{24}\right)
 \frac{1}{u}+\frac{8}{11}+\frac{1}{18}.
\]
By the classical bounds $223/71<\pi<22/7$ we have
$1<u<49/27$. But $F$ is convex for $u>0$, and substituting
$\lambda=52/9$ gives $F(1)<4$ and $F(49/27)<4$, a contradiction.
\end{proof}

\section{A bound for the conformal modulus}\label{sec:loops}

For the rest of the argument we consider the case $\chi(1)=1$.
Since the holonomy group is $\mu_3$ and $1,\tau=x+iy$ generate
the lattice, $\zeta=\chi(\tau)$ is a primitive cube root of unity.
Thus
\[
 Z(u+1,v)=Z(u,v),\qquad Z(u+x,v+y)=\zeta Z(u,v).
\]
We call the closed curve $u\mapsto Z(u,v)$ a parallel. Cutting
the cylinder along two parallels gives two strips. We close each
strip by filling its boundary curves. The integrals of a suitable
two-form over the fillings cancel in pairs. This allows us to bound
the height $y$ of the conformal cylinder in terms of $A$ and $r(L)$.

\begin{proposition}\label{prop:modulus}
If $A\le A_0$, $\chi(1)=1$ and $r(L)\ge\frac{9}{11}$, then
$y<\frac{6}{5}$.
\end{proposition}

\subsection{Cutting the lift along two parallels}

Let $X$ be the radial vector field on $\CC^3$. We put
\[
 \Omega=dz_0\wedge dz_1\wedge dz_2,\qquad
 \eta=\iota_X\Omega.
\]
Then $d\eta=3\Omega$. Multiplication by $\zeta$ preserves $\eta$
because $\zeta^3=1$. By \eqref{unitary},
\[
 Z^*\eta=\det_{\CC}(Z,Z_u,Z_v)\,du\wedge dv.
\]
Our choice of orientation and lift in Section~\ref{sec:horizontal}
gives $\det_{\CC}(Z,Z_u,Z_v)=\rho^2 e^{i\beta}$ by \eqref{phase}.
Each holonomy multiplier is a cube root of unity, so the
determinant is periodic with respect to the lattice. Hence for every $v_0$ we have
\[
 \left|\int_{v_0}^{v_0+y}\!\!\int_0^1
 \det_{\CC}(Z,Z_u,Z_v)\,du\,dv\right|=A r(L).
\]

We use Almgren's sharp Euclidean isoperimetric inequality
\cite[Theorem~10, p.~499]{Almgren} twice. A closed rectifiable
curve of length $\ell$ in $\CC^3$ bounds an integral two-current
of mass at most $\frac{\ell^2}{4\pi}$.
A compactly supported integral two-cycle $S$ of mass at most $B$
bounds an integral three-current of mass at most
$\frac{B^{\frac{3}{2}}}{6\sqrt\pi}$. We may project either filling
onto a closed ball containing its boundary. This projection fixes
the boundary and does not increase the mass. Hadamard's inequality
gives $|\Omega|\le 1$ on every orthonormal triple of real vectors.
If $P$ is the resulting three-current with $\partial P=S$,
Stokes' theorem for currents gives
\begin{equation}\label{eq:current}
 \left|\int_S\eta\right|=3\left|\int_P\Omega\right|
 \le 3\,\operatorname{Mass}(P)\le\frac{B^{\frac{3}{2}}}{\sqrt{4\pi}}.
\end{equation}

We parametrize the parallels by the fraction of the area swept out
from $v=0$. We write
\[
 E(v)=\int_0^1\rho(u,v)^2\,du,\qquad
 \ell(v)=\int_0^1\rho(u,v)\,du,\qquad
 s(v)=\frac{1}{A}\int_0^v E(w)\,dw.
\]
Both $E$ and $\ell$ have period $y$. Since $E>0$ and
$\int_0^y E(v)\,dv=A$, the function $s$ increases strictly and
$s(v+y)=s(v)+1$. Define $q(s(v))=\frac{\ell(v)^2}{4\pi A}$. Then $q$ is positive
and has period one, and the parallel at $s$ bounds a filling of
mass at most $Aq(s)$. To see how $q$ controls the height of the
cylinder, we use $\ell(v)^2\le E(v)$ and $ds=\frac{E(v)}{A}\,dv$.
These give
\begin{equation}\label{eq:recip}
 4\pi y\le 4\pi\int_0^y\frac{E(v)}{\ell(v)^2}\,dv
 =\int_0^1\frac{ds}{q(s)}.
\end{equation}

We cut at $s$ and $s+p$, where $0<p<1$. We orient each parallel
$\gamma_s$ by increasing $u$ and both strips by $du\wedge dv$.
Let $C_1$ and $C_2$ be the currents obtained by mapping the two
strips into $\CC^3$ by $Z$. In the area parameter, the strips
correspond to the intervals $[s,s+p]$ and $[s+p,s+1]$.
Their masses are at most $pA$ and $(1-p)A$, respectively.
Their boundaries are
\[
 \partial C_1=\gamma_s-\gamma_{s+p},\qquad
 \partial C_2=\gamma_{s+p}-\zeta_\#\gamma_s.
\]
Indeed, $\gamma_{s+1}=\zeta_\#\gamma_s$ as currents since the
translation by $x$ only shifts the initial point of the curve.
For each $\sigma\in\{s,s+p\}$, choose a compactly supported
integral two-current $D_\sigma$ with $\partial D_\sigma=\gamma_\sigma$
and mass at most $Aq(\sigma)$.
We obtain two integral cycles
\[
 S_1=C_1-D_s+D_{s+p},\qquad
 S_2=C_2-D_{s+p}+\zeta_\# D_s.
\]
In the sum of their integrals of $\eta$, the two integrals over
$D_{s+p}$ cancel. Those over $D_s$ and $\zeta_\# D_s$ also
cancel since $\zeta^*\eta=\eta$. Consequently
\[
 A r(L)=\left|\int_{S_1}\eta+\int_{S_2}\eta\right|.
\]
The two fillings contribute at most $AQ$ to the mass of each
cycle, where $Q=q(s)+q(s+p)$. We apply \eqref{eq:current} with
the bounds $A(p+Q)$ and $A(1-p+Q)$ and divide by $A$. We obtain
\begin{equation}\label{eq:twocaps}
 (p+Q)^{\frac{3}{2}}+(1-p+Q)^{\frac{3}{2}}
 \ge r(L)\sqrt{\frac{4\pi}{A}}.
\end{equation}
By continuity this also holds for $p=0,1$.

\subsection{Estimating the height of the cylinder}

\begin{proof}[Proof of Proposition~\ref{prop:modulus}]
By \eqref{eq:recip}, it suffices to bound the integral of
$\frac{1}{q}$. We first show that
\begin{equation}\label{eq:pairq}
 q(s)+q(s+p)\ge a\bigl(1-c(1-2p)^2\bigr),\qquad
 a=\frac{3}{20},\quad c=\frac{4}{5}.
\end{equation}
Since $\pi/\sqrt3<49/27$, the right side of \eqref{eq:twocaps}
is at least $\frac{9}{11}\sqrt{3\sqrt3/\pi}>\frac{81}{77}$.
The left side increases with $Q$. At $Q=a(1-ct)$, where
$t=(1-2p)^2$, it equals $H(t)=U^{3/2}+V^{3/2}$ with
\[
 B=\frac{1}{2}+a(1-ct),\qquad U=B+\frac{\sqrt t}{2},\qquad
 V=B-\frac{\sqrt t}{2}.
\]
Both $U$ and $V$ are positive. Set $S=\sqrt U+\sqrt V$.
Since $\sqrt U-\sqrt V=\sqrt t/S$, differentiation gives
\[
 H'(t)=\frac{3}{2}\left(\frac{1}{4S}-acS\right),
 \qquad 0<t<1.
\]
As $t$ increases, $S^2=2B+2\sqrt{B^2-t/4}$ decreases, so $H'$
increases. Thus $H$ is convex on $[0,1]$. At the endpoints,
\[
 H(0)=2\left(\frac{13}{20}\right)^{3/2}<\frac{81}{77},\qquad
 H(1)=(1+\delta)^{3/2}+\delta^{3/2}<\frac{81}{77},
 \quad \delta=a(1-c)=\frac{3}{100}.
\]
The first comparison follows by squaring. For the second, use
$\sqrt{1+\delta}\le1+\delta/2$ and $\sqrt \delta<1/5$.
This proves \eqref{eq:pairq}.

To estimate how often $q$ can be small, put
$h(s)=1-\frac{2q(s)}{a}$ on $\RR/\ZZ$. By \eqref{eq:pairq},
\begin{equation}\label{eq:paired-deficit}
 h(s)+h(s+p)\le 2c(1-2p)^2,\qquad 0\le p\le1.
\end{equation}
Taking $p=0$ gives $h\le c$. Translate $s$ so that
$d=h(0)=\max h$. If $d\le0$, then $4\pi y\le\frac{2}{a}$
and we are done. Assume $0<d\le c$.

For $0<u<d$, any two points in $\{h>u\}$ have circular
distance at most $\frac{1}{2}(1-\sqrt{\frac{u}{c}})$ by
\eqref{eq:paired-deficit}. A nonempty subset of the circle
$\RR/\ZZ$ of diameter $D<\frac{1}{2}$ has outer measure at most
$D$. Indeed, after taking its closure and choosing a farthest
pair as $0,D$, the set lies in $[0,D]\cup[1-D,2D]$, where
the second interval may be empty. Translating the part in
the second interval by $-\frac{1}{2}$ places it in $[0,D]$
without meeting the first part, since the set contains no
antipodal pair. Consequently
\[
 |\{h>u\}|\le\frac{1}{2}\left(1-\sqrt{\frac{u}{c}}\right).
\]
Write $h_\pm=\max\{\pm h,0\}$, so that
\[
 \frac{1}{1-h}=1+\frac{h_+}{1-h_+}-\frac{h_-}{1+h_-}.
\]
Integrating over the positive levels gives
\[
 \int_0^1\frac{h_+}{1-h_+}\,ds
 =\int_0^d\frac{|\{h>u\}|}{(1-u)^2}\,du
 \le\frac{1}{2}\int_0^d\left(1-\frac{u}{4}\right)du
 =\frac{d}{2}-\frac{d^2}{16}.
\]
Here we used $(1-\sqrt{u/c})/(1-u)^2\le1-u/4$ for $0\le u\le c$.
After rearranging and squaring, it suffices to check
$u(3-u)^4\le16/c$. The maximum occurs at $u=3/5$ and equals
$\frac{3}{5}(\frac{12}{5})^4<20=16/c$.

For the negative part, \eqref{eq:paired-deficit} with $s=0$ gives
$h_-(p)\ge z(p):=(d-2c(1-2p)^2)_+$. Integrating this parabola
and its square over $[0,1]$ gives
\[
 I:=\int_0^1 z\,dp=\frac{2d^{3/2}}{3\sqrt{2c}},\qquad
 \int_0^1 z^2\,dp=\frac{4d}{5}I=cdI.
\]
By monotonicity of $x/(1+x)$ and Cauchy--Schwarz,
\[
 \int_0^1\frac{h_-}{1+h_-}\,dp
 \ge\int_0^1\frac{z}{1+z}\,dp
 \ge\frac{I^2}{\int_0^1 z(1+z)\,dp}
 =\frac{I}{1+cd}.
\]
Consequently
\[
 \int_0^1\frac{ds}{1-h(s)}\le
 F(d):=1+\frac{d}{2}-\frac{d^2}{16}
       -\frac{2d^{3/2}}{3\sqrt{2c}(1+cd)}.
\]
To see that $F$ is increasing, set $t=cd$. Since $0\le t\le1$,
we have $1+t/3\le\sqrt{1+t}$ and $t/(1+t)^3\le4/27$, with
the latter maximum at $t=1/2$. Thus
\[
 F'(d)=\frac{1}{2}-\frac{d}{8}
 -\frac{\sqrt t(1+t/3)}{\sqrt2\,c(1+t)^2}
 \ge\frac{2}{5}-\frac{5}{6\sqrt6}>0.
\]
Using $\sqrt2>24/17$ and $\pi>223/71$, we obtain
\[
 F(d)\le F(c)=\frac{34}{25}-\frac{20\sqrt2}{123}
 <\frac{9\pi}{25}.
\]
Thus $4\pi y\le 2F(d)/a<4\pi\cdot\frac{6}{5}$ by \eqref{eq:recip}.
\end{proof}

\section{An upper bound for the average phase}\label{sec:localphase}

We continue to assume $\chi(1)=1$.
The next estimate contradicts Theorem~\ref{thm:phasefloor}
in the range of moduli given by Proposition~\ref{prop:modulus}.

\begin{proposition}\label{prop:upper}
Suppose that $A\le A_0$ and $\chi(1)=1$. If $y\le\frac{6}{5}$,
then $r(L)<\frac{9}{11}$.
\end{proposition}

We bound the mean length of the parallels from below. To estimate
the phase integral, we then split $Z$ on each parallel into its
mean and its oscillation. We control the mean by integration by
parts and the oscillation by comparing pairs of points.

\subsection{The mean length of the parallels}

For the energy and length of the parallels we have
\begin{equation}\label{eq:localperiods}
 \int_0^y E(v)\,dv=A,\qquad
 \int_0^y \ell(v)\,dv\ge
 \frac{2\pi\sqrt2}{3}\frac{y}{\sqrt{y^2+\frac{1}{4}}}.
\end{equation}
The first identity follows from conformality. For the second,
fix $u_0$ and consider $s\mapsto Z(u_0+sx,sy)$ for $0\le s\le1$.
This horizontal path has speed $|\tau|\rho(u_0+sx,sy)$ and its
endpoints differ by the factor $\zeta$. Averaging the length bound
\eqref{eq:horizontal-length} in $u_0$ and using periodicity in $u$ gives
\[
 \frac{2\pi\sqrt2}{3}\le
 \int_0^1\!\!\int_0^1|\tau|\rho(u_0+sx,sy)\,ds\,du_0
 =\frac{|\tau|}{y}\int_0^y\ell(v)\,dv.
\]
Now use $|\tau|^2=x^2+y^2\le\frac{1}{4}+y^2$.

\subsection{A determinant identity on the cylinder}

On each parallel we define the mean vector $b(v)$ and the
weighted mean $B(v)$ by
\[
 b(v)=\int_0^1 Z(u,v)\,du,\qquad
 B(v)=\frac{1}{E(v)}\int_0^1|1-Z(u,v)^*b(v)|\,\rho(u,v)^2\,du.
\]
Since $|\det_{\CC}(Z,Z_u,Z_v)|=\rho^2$, the term $E(v)B(v)$
below bounds the contribution of $Z-b$ along the parallel.
\begin{equation}\label{eq:localphase}
 A r(L)\le\int_0^y
 \left(E(v)B(v)+\frac{\ell(v)^2}{2}
              \min\left\{1,\frac{\ell(v)}{2\pi}\right\}\right)dv.
\end{equation}
In the unitary frame \eqref{unitary} the coefficient of $Z$ in
$b$ is $Z^*b$, so $\det(b,Z_u,Z_v)=Z^*b\,\det(Z,Z_u,Z_v)$,
where $\det$ denotes the complex determinant. Using the complex
bilinear cross product, set $J(v)=\int_0^1 Z\times Z_u\,du$.
Integration by parts in the periodic variable $u$ gives
\[
 J'(v)=\int_0^1(Z_v\times Z_u+Z\times Z_{uv})\,du
      =-2\int_0^1 Z_u\times Z_v\,du.
\]
Hence $\int_0^1\det(b,Z_u,Z_v)\,du=-\frac{1}{2}b^{\mathsf T}J'$.
Translation by $y$ in $v$ multiplies $b$ by $\zeta$ and $J$ by
$\zeta^2$, since the shift in $u$ does not affect either integral.
The bilinear pairing $b^{\mathsf T}J$ therefore has period $y$.
We integrate by parts in $v$ to find
\begin{align*}
 &\int_0^y\!\!\int_0^1\det(Z,Z_u,Z_v)\,du\,dv\\
 &\quad=\int_0^y\!\!\int_0^1(1-Z^*b)\det(Z,Z_u,Z_v)\,du\,dv
   +\frac{1}{2}\int_0^y(b')^{\mathsf T}J\,dv.
\end{align*}
The left side has modulus $A r(L)$. The modulus of the first
term on the right is at most $\int_0^y E(v)B(v)\,dv$.

To estimate the last term, we use $|Z_v|=|Z_u|=\rho$ to get
\[
 |b'(v)|\le\int_0^1|Z_v|\,du=\ell(v),\qquad
 |J(v)|\le\int_0^1 |Z|\,|Z_u|\,du=\ell(v).
\]
Here we used $|X\times Y|^2=|X|^2|Y|^2-|X^*Y|^2$.
For a second bound, parametrize the parallel by $W(s)$ on $[0,1]$
with constant speed $\ell(v)$. Since $J=\int Z\times dZ$ is
independent of the parametrization and $W(1)=W(0)$, we may
subtract the mean $\bar W$ in the first factor. Cauchy--Schwarz
and the periodic Wirtinger inequality give
\[
 |J(v)|=\left|\int_0^1(W-\bar W)\times W_s\,ds\right|
 \le\|W-\bar W\|_2\|W_s\|_2
 \le\frac{\|W_s\|_2^2}{2\pi}=\frac{\ell(v)^2}{2\pi}.
\]
Indeed, every nonzero Fourier mode has angular frequency of
absolute value at least $2\pi$. Taking the better of the two
bounds on $|J(v)|$ proves \eqref{eq:localphase}.

\subsection{Estimates on a single parallel}

Fix $v$, suppress it from the notation and set
$t=\ell/\sqrt E$. By Cauchy--Schwarz, $0<t\le1$, with equality
at $1$ precisely for constant speed.

\begin{lemma}\label{lem:localbounds}
If $0<\ell\le2\pi$, then
\begin{equation}\label{eq:localarc}
 B\le t^2\left(1-\frac{2}{\ell}\sin\frac{\ell}{2}\right)
        +(1-t^2)\left(1-\cos\frac{\ell}{2}\right).
\end{equation}
If $\ell\ge2\pi$, then
\begin{equation}\label{eq:localchord}
 B\le 2-\frac{2\pi}{\ell}t^2.
\end{equation}
\end{lemma}

\begin{proof}
Let $d$ be the length of the shorter arc between $u$ and $u'$
on the parallel. We claim that
\begin{equation}\label{eq:localpair}
 |1-Z(u)^*Z(u')|\le\kappa(d),\qquad
 \kappa(d)=1-\cos\bigl(\min\{d,\pi\}\bigr).
\end{equation}
Parametrize this arc by arclength and denote it by $W(s)$.
For $h(s)=|1-W(0)^*W(s)|$, horizontality gives
\[
 |h'|\le |W(0)^*W'|
 \le\sqrt{1-|W(0)^*W|^2}\le\sqrt{2h-h^2}
 \quad\text{almost everywhere}.
\]
Indeed, $W'(s)$ is a unit vector in the Hermitian orthogonal
complement of $W(s)$. Projecting $W(0)$ onto this complement
gives the middle inequality. The last one follows from the
reverse triangle inequality $|W(0)^*W|\ge|1-h|$.
For $0<\alpha<1$ the function $\arccos(\alpha(1-h(s)))$ thus has
derivative of absolute value at most one almost everywhere.
Since $h(0)=0$, we get
$\arccos(\alpha(1-h(d)))\le\arccos\alpha+d$.
Letting $\alpha\uparrow1$ gives \eqref{eq:localpair} for $d\le\pi$.
For $d\ge\pi$ we use $h(d)\le2$.

Average \eqref{eq:localpair} in $u'$ against $du'$ and in $u$
against $\frac{\rho(u)^2}{E}\,du$. By the definition of $b$,
the triangle inequality and symmetry in $u,u'$,
\[
 B\le\int_0^1\!\!\int_0^1\kappa(d)
       \frac{\rho(u)^2+\rho(u')^2}{2E}\,du\,du'.
\]
We split the density as
\[
 \frac{\rho(u)^2+\rho(u')^2}{2E}
 = t^2\frac{\rho(u)}{\ell}\frac{\rho(u')}{\ell}
   +\frac{(\rho(u)-\rho(u'))^2}{2E}.
\]
For two independent points with normalized arclength measure,
$d$ is uniform on $\left[0,\frac{\ell}{2}\right]$. Indeed,
for fixed $u$ the points within arclength $s$ of $u$ occupy
length $2s$ for $0\le s\le\frac{\ell}{2}$. The second term in the
density has mass $1-t^2$. Since $\kappa$ is nondecreasing,
\[
 B\le t^2\frac{2}{\ell}\int_0^{\ell/2}\kappa(s)\,ds
       +(1-t^2)\kappa(\ell/2).
\]
For $\ell\le2\pi$, integrating $1-\cos s$ gives \eqref{eq:localarc}.
For $\ell\ge2\pi$, $\kappa(s)=2$ on $[\pi,\ell/2]$, so the integral
is $\pi+2(\ell/2-\pi)=\ell-\pi$. This gives \eqref{eq:localchord}.
\end{proof}

\subsection{A quadratic comparison and the area bound}

\begin{proof}[Proof of Proposition~\ref{prop:upper}]
To apply Lemma~\ref{lem:localbounds}, put $w=\frac{2\pi}{\ell}$
and recall that $t=\frac{\ell}{\sqrt E}$.
The identities $Et^2w=2\pi\ell$ and
$Et^2w^2=4\pi^2$ suggest a quadratic bound in $w$, since
\eqref{eq:localperiods} controls both terms after integration.
We claim that
\begin{equation}\label{eq:quadratic}
 B+t^2\left(\frac{1}{2}\min\left\{1,\frac{1}{w}\right\}
            +Cw-Dw^2\right)\le M,
\end{equation}
where
\[
 C=\sqrt2,\qquad D=\frac{5}{24},\qquad M=\frac{5}{2}+D.
\]
For $0<w\le1$, \eqref{eq:localchord} gives $B\le2-wt^2$.
Since $C-1<2D$ and $2w-w^2\le1$, the left side of
\eqref{eq:quadratic} is at most
\[
 2+t^2\left(\frac{1}{2}+(C-1)w-Dw^2\right)
 \le 2+t^2\left(\frac{1}{2}+D\right)\le M.
\]

For $w\ge1$ we have $\ell\le2\pi$. By \eqref{eq:localarc},
the left side of \eqref{eq:quadratic} is at most
\[
 (1-t^2)\left(1-\cos\frac{\pi}{w}\right)+t^2 f(w),
 \qquad
 f(w)=1-\frac{w}{\pi}\sin\frac{\pi}{w}
       +\frac{1}{2w}+Cw-Dw^2.
\]
We already have $f(1)\le M$. To control $f$ for larger $w$,
we use its tangent line at $w=3$. Differentiation gives
\begin{align*}
 f'(w)&=-\frac{1}{\pi}\sin\frac{\pi}{w}
       +\frac{1}{w}\cos\frac{\pi}{w}
       -\frac{1}{2w^2}+C-2Dw,\\
 w^3 f''(w)&=1+\pi\sin\frac{\pi}{w}-2Dw^3.
\end{align*}
On $[1,2]$ the last expression is concave, since sine is
decreasing and concave on $\left[\frac{\pi}{2},\pi\right]$ and
$w\mapsto\frac{\pi}{w}$ is convex. Its endpoint values $1-2D$
and $1+\pi-16D$ are positive. On $[2,\infty)$ it decreases
strictly, and its value at $3$ is $1+\frac{\pi\sqrt3}{2}-54D<0$.
Thus $f$ has a single inflection point $w_0\in(2,3)$.
We chose $D$ so that the tangent line at $3$ has intercept $M$.
Indeed,
\[
 f(3)-3f'(3)=\frac{5}{6}+9D=M,\qquad
 f'(3)=\sqrt2-\frac{41}{36}-\frac{\sqrt3}{2\pi}<0,
\]
since $\sqrt3/\pi>27/49$ and $\sqrt2<41/36+27/98$.
Concavity on $[w_0,\infty)$ gives $f(w)\le M+wf'(3)<M$.
On $[1,w_0]$ convexity gives the bound from the two endpoints.
Since $1-\cos(\pi/w)\le2<M$, this proves \eqref{eq:quadratic}.

Multiplying \eqref{eq:quadratic} by $E$, we find
\[
 EB+\frac{\ell^2}{2}\min\left\{1,\frac{\ell}{2\pi}\right\}
 \le ME-2\pi C\ell+4\pi^2D.
\]
Integrating in $v$ and using \eqref{eq:localphase} and
\eqref{eq:localperiods} with $C=\sqrt2$ gives
\[
 r(L)\le M+\frac{4\pi^2}{3A}\,y
 \left(\frac{5}{8}-\frac{2}{\sqrt{y^2+1/4}}\right)
 \le M+\sqrt3\,y
 \left(\frac{5}{8}-\frac{2}{\sqrt{y^2+1/4}}\right).
\]
The factor in parentheses is negative for $y\le6/5$, so the
second inequality follows from $A\le A_0$. The last expression
has derivative $\sqrt3\bigl(5/8-1/(2(y^2+1/4)^{3/2})\bigr)>0$
for $y\ge\sqrt3/2$. Evaluating at $y=6/5$ gives
\[
 r(L)\le\frac{65}{24}-\frac{57\sqrt3}{52}<\frac{9}{11},
\]
where the last inequality follows by squaring.
\end{proof}

\begin{proof}[Proof of Theorem~\ref{main}]
Suppose $A\le A_0$. Theorem~\ref{thm:phasefloor} gives
$r(L)>\frac{9}{11}$. If any shortest conformal period had
trivial holonomy, we could choose it as the first generator
and normalize it to one. Proposition~\ref{prop:modulus} would
give $y<\frac{6}{5}$ and Proposition~\ref{prop:upper} would
give $r(L)<\frac{9}{11}$, a contradiction.

Thus every shortest period has nontrivial holonomy. By the first
part of Proposition~\ref{prop:fourier}, $A\ge A_0$, so $A=A_0$.
The second part identifies $L$ with a projective unitary image
of $T$. Conversely, every projective unitary transformation is a Hamiltonian isometry
and preserves the area of $T$.
\end{proof}

\par\vspace{2mm}
\noindent\textbf{Acknowledgements.}
This work was supported by the National Natural Science Foundation
of China (Grant Nos. 12671062, 12201138, 12471048, W2521103)
and by the Natural Science Foundation of Henan Province
(Grant No. 262300421869).

\vskip 2mm
\noindent\textbf{AI Disclosure.}
The authors developed and independently verified the final proof.
ChatGPT (OpenAI) assisted in the search of the proof and AI-assisted tools
were used for additional checks of calculations and exposition.
The authors take full responsibility for the mathematical
content and references.

\end{document}